\documentclass[11pt,a4paper]{amsart}
\usepackage[T1]{fontenc}
\usepackage{lmodern}
\usepackage{amssymb}
\usepackage{microtype}
\usepackage[a4paper,textwidth=158mm,textheight=235mm,centering]{geometry}
\usepackage[hidelinks,pdfusetitle]{hyperref}

\newtheorem{theorem}{Theorem}[section]
\newtheorem{proposition}[theorem]{Proposition}
\newtheorem{lemma}[theorem]{Lemma}
\numberwithin{equation}{section}

\newcommand{\rec}{R}
\newcommand{\qp}{\mathcal{Q}}
\newcommand{\N}{\mathbb{N}}
\newcommand{\Z}{\mathbb{Z}}
\newcommand{\dist}[1]{\lVert #1\rVert}
\DeclareMathOperator{\lcm}{lcm}

\allowdisplaybreaks[1]

\title{Improved bounds for unit fractions}

\author{Huixi Li}
\address{School of Mathematical Sciences, Nankai University, Tianjin 300071, China}
\email{lihuixi@nankai.edu.cn}

\author{Zihan Zhang}
\address{School of Mathematical Sciences, Nankai University, Tianjin 300071, China}
\email{2211056@mail.nankai.edu.cn}

\hypersetup{
  pdftitle={Improved bounds for unit fractions},
  pdfauthor={Huixi Li and Zihan Zhang},
  pdfsubject={Reciprocal sums and recursive decomposition},
  pdfkeywords={Egyptian fractions, unit fractions, reciprocal sums, number theory}
}
\subjclass[2020]{Primary 11D68. Secondary 11B30, 11P05}
\keywords{Egyptian fractions, unit fractions, Fourier analysis}

\begin{document}

\begin{abstract}
We prove that there is an absolute constant $C>0$ such that, for all sufficiently large integers $N$, every subset $A\subseteq\{1,\ldots,N\}$ satisfying
\[
 \sum_{n\in A}\frac{1}{n}
 > \exp\!\sqrt{\log\log N\bigl(\log_3 N-\log_4 N+C\bigr)}
\]
contains a subset whose reciprocals sum to $1$.
Here $\log_j$ denotes the $j$-fold iterated natural logarithm.
The bound is smaller than every fixed positive power of $\log N$.
\end{abstract}
\maketitle

\section{Introduction}
\label{sec:introduction}

An \emph{Egyptian fraction representation} of a rational number is a finite sum of reciprocals of distinct positive integers, such as $1 = \frac{1}{2}+\frac{1}{3}+\frac{1}{6}$.
For a finite set $A$ of positive integers, we define its \emph{reciprocal sum} (or \emph{reciprocal mass}) by
\[
 \rec(A)=\sum_{n\in A}\frac{1}{n},
\]
with the convention that $\rec(\varnothing)=0$.

We study the quantitative form of a question about Egyptian fractions posed
by Erd\H{o}s and Graham \cite[p.~36]{ErdosGraham}.
How large must $\rec(A)$ be for an arbitrary set
$A\subseteq\{1,\ldots,N\}$ to contain a subset $B$ with
$\rec(B)=1$?  
The survey of Bloom and Elsholtz \cite{BloomElsholtz} gives broader background.

Erd\H{o}s and Graham \cite[p.~36]{ErdosGraham} asked whether every finite coloring of $\{2,3,\ldots\}$ contains a monochromatic finite subset whose reciprocals sum to $1$.
On the same page, they posed the stronger density question of whether every set of positive upper density has this property.
They also noted that divergence of the reciprocal sum does not suffice.
The primes have divergent reciprocal sum, but no finite set of distinct primes has reciprocal sum $1$.

Croot \cite[Corollary]{CrootColour} resolved the finite coloring question, and Bloom \cite[Theorem~1.2]{Bloom} proved the density conjecture. Every set $A\subseteq\N$ with positive upper density,
\[
 \limsup_{N\to\infty}\frac{|A\cap[1,N]|}{N}>0,
\]
contains a finite subset $B$ with $\rec(B)=1$. Bloom also gave a quantitative version phrased in terms of the reciprocal sum \cite[Theorem~1.3]{Bloom}. To formulate this quantitative problem, define
\[
 \lambda(N)=\max\left\{\rec(A)\ \middle|\
 A\subseteq\{1,\ldots,N\},\quad
 \rec(B)\ne 1\text{ for every }B\subseteq A\right\}.
\]
Thus $\lambda(N)$ is the largest reciprocal mass a subset of $\{1,\ldots,N\}$ can have while avoiding all representations of $1$.
Bloom \cite[Theorem~1.3]{Bloom} and later Liu and Sawhney \cite{LiuSawhney} established the upper bounds
\begin{equation}\label{eq:previous-lambda}
 \lambda(N)\ll\frac{\log N\,\log_3 N}{\log\log N},
 \qquad
 \lambda(N)\ll_\varepsilon(\log N)^{4/5+\varepsilon},
\end{equation}
where the second bound holds for every fixed $\varepsilon>0$.
A construction of Pomerance, recorded by Croot \cite[p.~15]{CrootThesis},
gives $\lambda(N)\gg(\log\log N)^2$.
For a proof, see \cite[Theorem~A.1]{Bloom}.

Our main result gives an upper bound for $\lambda(N)$ below every
fixed positive power of $\log N$.

\begin{theorem}\label{thm:one}
There is an absolute constant $C>0$ such that, for all sufficiently large integers $N$,
\begin{equation}\label{eq:quantitative-bound-intro}
 \lambda(N)\le
 \exp\!\sqrt{\log\log N\bigl(\log_3 N-\log_4 N+C\bigr)}.
\end{equation}
Therefore, for each fixed $\varepsilon>0$ and all sufficiently large $N$ depending on $\varepsilon$, every set $A\subseteq\{1,\ldots,N\}$ satisfying
\[
 \rec(A)\ge
 \exp\!\left((1+\varepsilon)\sqrt{\log\log N\,\log_3 N}\right)
\]
contains a subset $B$ with $\rec(B)=1$.
\end{theorem}

Since $\sqrt{\log\log N\,\log_3 N}=o(\log\log N)$,
\eqref{eq:quantitative-bound-intro} gives 
$\lambda(N)\le(\log N)^{o(1)}$ suggested by
Bloom \cite[Section~1]{Bloom} and later posed as an open problem by
Liu and Sawhney \cite{LiuSawhney}.

The main step is a recursive decomposition of an arbitrary set of denominators. Consider a class of denominators $pm$ with a
common large prime $p$. If a set of cofactors $m$ represents one,
multiplying the denominators by $p$ gives a representation of $1/p$.
If the cofactors represent every multiple of $1/Q$ in an interval,
we can first choose $pa/Q$ in that interval, then recover $a/Q$ in the
original class. We can thus add contributions from different classes
on their associated grids. Proposition~\ref{prop:ambient-decomposition}
gives the resulting decomposition and bounds the reciprocal sum left over.

The selection argument starts with the Fourier method of
Croot \cite{CrootShort,CrootColour}. Liu and Sawhney
\cite{LiuSawhney} choose the sampling
probability so that the expected reciprocal sum equals the target $r$.
The major arc then gives a positive main term. To control the minor
arcs, one needs a common multiple in a short interval for the prime
powers whose multiples contribute little to Fourier decay.
Croot's deletion procedure \cite[Lemma~4]{CrootColour} removes
prime power classes of small normalized reciprocal sum.
Croot \cite[Section~6]{CrootColour} uses divisors of a product of two
differences to control denominators missed by two candidate integers.
Bloom \cite[Proposition~5.1]{Bloom} compares the candidates and passes
to a subset when the required common multiple is missing.

We refine the estimate of Liu and Sawhney \cite{LiuSawhney} for the reciprocal sum of rough factors.
We use the same separation into large and small prime factors,
but sum only over factors that actually occur.
Lemma~\ref{lem:rough} bounds their reciprocal sum using the ratio
of their largest and smallest values.
On an interval $[Ne^{-U},N]$, the resulting bound has order
$\log\log N$ instead of $(\log N)(\log\log N)/U$.
This reduces the reciprocal sum required from a prime power class
to obtain a useful candidate multiple.

We also allow $O(\log\log N)$ candidate integers instead of requiring
at most two. Each candidate then needs only a fixed positive lower
bound for its weight in primes greater than $(\log N)^2$.
The candidates must still account for almost all the relevant
reciprocal sum. Lemmas~\ref{lem:divisor-moments} and~\ref{lem:cover}
prove this by an estimate for divisors of a product of differences,
with a bound uniform in the number of candidates.
Proposition~\ref{prop:selection} then increases the ratio of reciprocal
sum to prime weight until the required common multiple property
holds. Together, these steps allow selection from an initial
reciprocal sum of order $(\log\log N)^4$ under the stated conditions.

Proposition~\ref{prop:uniform-smooth-block} selects one set before
choosing the target. It represents every integer multiple of $1/Q$
in a specified interval, where $Q$ is the least common multiple of
the selected set. This gives the interval of targets needed for the
cofactor argument above.

Croot \cite[Proposition~1]{CrootShort} already removes large prime
factors from the denominator of a sum by deleting terms from a full
interval. Our decomposition must work inside an arbitrary prescribed
set and its arbitrary cofactor subsets.
After discarding multiples of sufficiently large prime powers of
exponent at least two, we retain the classes with a large prime
factor and apply the same decomposition to their cofactors.
Each returned set may have reciprocal sum below one.
Lemma~\ref{lem:two-grids} adds represented intervals from disjoint
sets when their associated integers have a large common divisor.
Lemma~\ref{lem:ambient-fusion} combines the returned sets into sets
that again contain a representation of one and retain the interval
property, leaving reciprocal sum $O(\log\log N)$ unused.

The original parameter $N$ remains fixed when prime weights and
endpoint errors are measured. The error after combining disjoint
sets has the same form as before, as expressed by
\eqref{eq:error-addition}. The conditions recorded in
\eqref{eq:decomposition-properties} can therefore be used at every
depth of the recursion.
The loss from large prime classes consists of the cofactor
remainders, divided by their corresponding primes, and the small
remainder from the grouping. The full reciprocal sums of these
classes are not discarded.
This gives the recursive inequality in Lemma~\ref{lem:potential}.
Lemma~\ref{lem:potential} gives an explicit function satisfyingthis inequality. We use it to bound the remainder in Proposition~\ref{prop:ambient-decomposition}

Section~\ref{sec:fourier}
collects the prime power estimates and uses Fourier inversion to reduce
the representation of a rational target to an estimate on the minor arcs.
Section~\ref{sec:selection} uses divisibility in short intervals to
select a single set of denominators that represents every grid point
in a prescribed interval. Section~\ref{sec:decomposition} applies this
result recursively to the cofactors of large primes, combines the
resulting sets, and bounds the remaining reciprocal sum to prove
Theorem~\ref{thm:one}.

We write $\N=\{1,2,\ldots\}$ and $\Z$ for the integers.
All logarithms are natural. We write $\log\log x$ in full and set
$\log_1x=\log x$ and $\log_{j+1}x=\log(\log_jx)$ whenever the
expression is defined. For example, $\log_3x=\log(\log\log x)$.
The notation $f\ll g$, or $f=O(g)$, means that $|f|\le Cg$ for
an absolute constant $C>0$. Subscripts indicate any permitted
dependence of this constant. We write $f\asymp g$ when both
$f\ll g$ and $g\ll f$ hold, and $f=o(g)$ when $f/g\to0$.
All asymptotic statements refer to the size parameter tending
to infinity.

\section{Prime power estimates and the Fourier framework}
\label{sec:fourier}

We record the estimates for prime powers used below.
Lemmas~\ref{lem:inversion} and~\ref{lem:frequency-count} then give
the Fourier estimates used to prove Theorem~\ref{thm:one}.

Throughout, $p$ denotes a prime and $q$ denotes a prime power $p^j$ with $j\ge 1$. For a real number $u\ge 1$, define
\[
 \mathcal{L}(u)=\lcm(1,2,\ldots,\lfloor u\rfloor).
\]
By unique factorization, a prime $p$ divides $\mathcal{L}(u)$ to the largest power $p^j\le u$, so $\log\mathcal{L}(u)=\sum_{p^j\le u}\log p$.
The prime number theorem and Mertens' estimates give
\begin{equation}\label{eq:prime-estimates}
\begin{aligned}
 \log\mathcal{L}(u)&\sim u,\qquad
 \prod_{p\le u}(1-1/p)^{-1}\asymp\log u,\\
 \sum_{p\le u}\frac{1}{p}
  &=\log\log u+O(1),\\
 \sum_{q\le u}\frac{1}{q}
  &=\log\log u+O(1),
\end{aligned}
\end{equation}
The last estimate follows from the preceding one because the
reciprocals of all higher prime powers $p^j$, with $j\ge2$,
have a convergent sum.
Its tail satisfies
\begin{equation}\label{eq:higher-power-tail}
 \sum_{\substack{p^j>u\\j\ge 2}}\frac{1}{p^j}
 \ll \frac{\sqrt{u}}{u}+\sum_{m>\sqrt{u}}\frac{1}{m^2}
 \ll u^{-1/2}.
\end{equation}
Indeed, for each prime $p\le\sqrt{u}$, if $j_p\ge 2$ is the least exponent with $p^{j_p}>u$, then the geometric series $\sum_{j\ge j_p} p^{-j}\le 2p^{-j_p}<2/u$, and there are at most $\sqrt{u}$ such primes.
For $p>\sqrt{u}$, all powers with $j\ge2$ contribute at most $2/p^2$.

We will also need a rough upper bound for the reciprocal sum of prime powers in a range $(z,N]$.
The more precise form of Mertens' estimate writes the prime
reciprocal sum as $\log\log u$ plus a constant and an error
$O(1/\log u)$.
By \eqref{eq:higher-power-tail}, the same statement holds for
all prime powers, with a different constant.
Subtracting the estimates at $u=N$ and $u=z$ cancels that
constant. Since $\log(1+x)\le x$ for $x\ge0$, we obtain,
uniformly for $2\le z\le N$,
\begin{equation}\label{eq:tail-powers}
 \sum_{z<q\le N}\frac{1}{q}
 =\log\frac{\log N}{\log z}+O\left(\frac{1}{\log z}\right)
 \ll\frac{1+\log(N/z)}{\log z}.
\end{equation}

We now set up the Fourier framework.
For real $v$, write $e(v)=\exp(2\pi i v)$ and $\dist{v}=\min_{j\in\Z}|v-j|$ for the distance from $v$ to the nearest integer.
We follow Liu and Sawhney \cite{LiuSawhney} in choosing the sampling probability and expanding the characteristic function near zero.

\begin{lemma}\label{lem:inversion}
Let $1\le M\le N$, let $A\subseteq[M,N]\cap\N$ be nonempty, and let $Q$ be a positive integer divisible by every element of $A$.
Form a random subset of $A$ by selecting each $n\in A$ independently with probability $0<\theta\le 1/2$.
Let $T$ be the reciprocal sum of the chosen subset, set $r=\theta\rec(A)$, and define
\[
 \sigma^2=\theta(1-\theta)\sum_{n\in A}\frac{1}{n^2},
 \qquad
 \Phi(t)=e(-rt)\prod_{n\in A}\bigl(1-\theta+\theta e(t/n)\bigr).
\]
If $Qr\in\Z$, then
\begin{equation}\label{eq:inversion}
 \Pr(T=r)=\frac{1}{Q}\int_{-Q/2}^{Q/2}\Phi(t)\,dt.
\end{equation}
For every real $t$,
\begin{equation}\label{eq:decay}
 |\Phi(t)|\le
 \exp\!\left(-8\theta(1-\theta)\sum_{n\in A}\dist{t/n}^2\right).
\end{equation}
Moreover, along any sequence of such choices for which $M\sigma\to\infty$,
\begin{equation}\label{eq:central}
 \int_{-M/2}^{M/2}\Phi(t)\,dt
 =\frac{1+o(1)}{\sqrt{2\pi}\,\sigma}.
\end{equation}
\end{lemma}

\begin{proof}
For each $n\in A$, let $X_n\in\{0,1\}$ be the indicator random variable of the event that $n$ is selected.
Then $T=\sum_{n\in A} X_n/n$.
Since $\mathbb{E}[X_n]=\theta$ and $\operatorname{Var}(X_n)=\theta(1-\theta)$, linearity of expectation gives $\mathbb{E}[T]=r$, and independence of the $X_n$ gives $\operatorname{Var}(T)=\sigma^2$ as well as the identity
\[
 \mathbb{E}\bigl[e(t(T-r))\bigr]
 =e(-rt)\prod_{n\in A}\mathbb{E}\bigl[e(tX_n/n)\bigr]
 =\Phi(t).
\]
Because each $Q/n$ and $Qr$ are integers, so is
$Q(T-r)=\sum_{n\in A}X_n(Q/n)-Qr$.
With the change of variables $t=Qu$, we obtain
\[
 \frac1Q\int_{-Q/2}^{Q/2}e(t(T-r))\,dt
 =\int_{-1/2}^{1/2}e\bigl(uQ(T-r)\bigr)\,du
 =\begin{cases}1,&T=r,\\0,&T\ne r.\end{cases}
\]
There are only finitely many outcomes, so expectation and
integration can be interchanged. This proves \eqref{eq:inversion}.
Every subset $B\subseteq A$ has positive probability
$\theta^{|B|}(1-\theta)^{|A|-|B|}$.
Hence $\Pr(T=r)>0$ is equivalent to the existence of a subset
$B\subseteq A$ with $\rec(B)=r$.

To prove \eqref{eq:decay}, expand the squared modulus of a single factor. For every real $v$,
\[
 |1-\theta+\theta e(v)|^2
 =(1-\theta+\theta\cos(2\pi v))^2+\theta^2\sin^2(2\pi v)
 =1-4\theta(1-\theta)\sin^2(\pi v).
\]
Since $|\sin(\pi v)|=\sin(\pi\dist{v})$ and $\sin(\pi u)\ge 2u$ on $[0,1/2]$ (by concavity of $\sin$), we have $4\sin^2(\pi v)\ge 16\dist{v}^2$.
Applying the elementary inequality $1-u\le e^{-u}$ and taking square roots gives
\[
 |1-\theta+\theta e(v)|
 \le\exp\bigl(-8\theta(1-\theta)\dist{v}^2\bigr).
\]
Multiplying this bound over $n\in A$ and noting $|e(-rt)|=1$ proves \eqref{eq:decay}.

It remains to establish the major arc asymptotic \eqref{eq:central}.
For any real $z$ with $|z|\le 1/2$, Taylor's theorem gives $e^{iz}=1+iz-\frac{1}{2}z^2+O(|z|^3)$.
Setting $w=\theta(e^{iz}-1)$, we have $|w|\le\theta|z|\le 1/4$, so the power series $\log(1+w)=w-\frac{1}{2}w^2+O(|w|^3)$ converges and gives
\[
 \log(1-\theta+\theta e^{iz})
 =i\theta z-\frac{\theta(1-\theta)}{2}z^2+O(\theta|z|^3),
\]
with an implied constant independent of $\theta\in(0,1/2]$.

Now suppose $|t|\le M/(4\pi)$.
For every $n\in A$, we have $n\ge M$ and hence $|2\pi t/n|\le 1/2$.
Applying the preceding expansion with $z=2\pi t/n$ and summing over $n\in A$, the linear terms sum to $2\pi i t\,\theta\rec(A)=2\pi i rt$, which cancels the term $-2\pi i rt$ from the factor $e(-rt)$.
The quadratic terms sum to $-2\pi^2\sigma^2 t^2$, and the cubic error is bounded by using $1/n\le1/M$ and $1-\theta\ge1/2$ to obtain
\[
 \theta\sum_{n\in A}\frac{1}{n^3}
 \le\frac{\theta}{M}\sum_{n\in A}\frac{1}{n^2}
 =\frac{\sigma^2}{M(1-\theta)}
 \le\frac{2\sigma^2}{M}.
\]
Therefore,
\begin{equation}\label{eq:gaussian-expansion}
 \Phi(t)=\exp\!\left(-2\pi^2\sigma^2 t^2
          +O\!\left(\frac{\sigma^2|t|^3}{M}\right)\right)
 \qquad\left(|t|\le\frac{M}{4\pi}\right).
\end{equation}
For every $|t|\le M/2$, each $n\in A$ satisfies $|t|/n\le 1/2$, so $\dist{t/n}=|t|/n$. Thus \eqref{eq:decay} gives $|\Phi(t)|\le \exp(-8\sigma^2 t^2)$ throughout $[-M/2,M/2]$.

Finally, make the change of variables $u=\sigma t$. On any fixed bounded interval $[-T_0,T_0]$, the expansion \eqref{eq:gaussian-expansion} gives
\[
 \Phi(u/\sigma)
 =\exp\!\left(-2\pi^2 u^2+O\!\left(\frac{|u|^3}{M\sigma}\right)\right)
 \longrightarrow e^{-2\pi^2 u^2}
\]
uniformly as $M\sigma\to\infty$.
Outside $[-T_0,T_0]$ (and still within $|u|\le M\sigma/2$), the tail is dominated by $|\Phi(u/\sigma)|\le e^{-8u^2}$, whose integral over $|u|>T_0$ tends to $0$ as $T_0\to\infty$.
Therefore,
\[
 \sigma\int_{-M/2}^{M/2}\Phi(t)\,dt
 \longrightarrow \int_{-\infty}^{\infty}e^{-2\pi^2 u^2}\,du
 =\frac{1}{\sqrt{2\pi}},
\]
which proves \eqref{eq:central}. (Note that $\Phi(-t)=\overline{\Phi(t)}$, so the integral over any symmetric interval is real.)
\end{proof}

Because $Q/n$ and $Qr$ are integers, $\Phi(t)$ has period $Q$. We divide one period $[-Q/2,Q/2]$ into the \emph{major arc} and \emph{minor arcs}, defined by
\[
 \mathfrak{M}=[-M/2,M/2],\qquad
 \mathfrak{m}=[-Q/2,Q/2]\setminus\mathfrak{M}.
\]
Equation~\eqref{eq:inversion} then becomes
\begin{equation}\label{eq:arc-split}
 Q\Pr(T=r)=\int_{\mathfrak{M}}\Phi(t)\,dt+\int_{\mathfrak{m}}\Phi(t)\,dt.
\end{equation}
In all our applications we take $1/3\le r\le\rec(A)/2$.
The target $r$ may grow with $N$ in Sections~\ref{sec:selection}
and~\ref{sec:decomposition}.
Using $1/(Nn)\le 1/n^2\le 1/(Mn)$, $1/2\le 1-\theta\le 1$, and $\theta\rec(A)=r$, we always have the simple variance bounds
\begin{equation}\label{eq:variance}
 \frac{r}{2N}\le\sigma^2\le\frac{r}{M}.
\end{equation}
In particular, whenever $r\ge 1/3$, $M/\sqrt{N}\to\infty$, and $r/M\to 0$, \eqref{eq:variance} forces $M\sigma\to\infty$ and $\sigma\to 0$, so the major arc integral in \eqref{eq:central} is positive and tends to $+\infty$.
It then suffices to show that $\int_{\mathfrak{m}}|\Phi(t)|\,dt=o(1)$.

To connect the decay exponent $\sum_{n\in A}\dist{t/n}^2$ to divisibility properties of integers near $t$, fix a scale $2\le K<M$ and let $I_t=[t-K/2,t+K/2]$ be the interval of length $K$ centered at $t$.
If a denominator $n\in A$ has no multiple in $I_t$, then the distance from $t$ to the nearest multiple of $n$ is at least $K/2$.
Since that distance is $n\dist{t/n}$, it follows that
\begin{equation}\label{eq:distance-from-multiple}
 \dist{t/n}^2\ge\frac{K^2}{4n^2}\ge\frac{K^2}{4Nn}.
\end{equation}

The following lemma is an integral form of the minor arc frequency count of Liu and Sawhney \cite{LiuSawhney}.
Its common multiple condition will be verified in
Section~\ref{sec:selection} after selecting a suitable subset.

\begin{lemma}\label{lem:frequency-count}
Assume the hypotheses and notation of Lemma~\ref{lem:inversion},
including $Qr\in\Z$, and let $2\le K<M$.
Let $\mathcal F\subseteq[2,N]\cap\N$ have least common multiple $Q$.
Suppose each $n\in A$ is divisible by at most $D$ elements of
$\mathcal F$, where $D\ge1$. For $q\in\mathcal F$, define
\[
 E_q(t)=\sum_{\substack{n\in A\\q\mid n}}\dist{t/n}^2.
\]
Let $V\subseteq[-Q/2,Q/2]\setminus[-M/2,M/2]$ be measurable.
Suppose that for every $t\in V$, the interval
$I_t=[t-K/2,t+K/2]$ contains an integer divisible by every
$q\in\mathcal F$ satisfying
\[
 E_q(t)<2D\theta^{-1}\log N.
\]
Then
\[
 \int_V|\Phi(t)|\,dt=O(N^{-5}).
\]
\end{lemma}

\begin{proof}
Fix $t\in V$, and let $s$ be the number of $q\in\mathcal F$
for which $E_q(t)\ge2D\theta^{-1}\log N$.
Every denominator occurs in at most $D$ of these sums, so
\[
 2sD\theta^{-1}\log N
 \le\sum_{q\in\mathcal F}E_q(t)
 =\sum_{n\in A}|\{q\in\mathcal F\mid q\mid n\}|\dist{t/n}^2
 \le D\sum_{n\in A}\dist{t/n}^2.
\]
Substituting into \eqref{eq:decay} gives
\begin{equation}\label{eq:decay-s}
 |\Phi(t)|
 \le\exp\bigl(-16(1-\theta)s\log N\bigr)
 \le N^{-8s},
\end{equation}
since $1-\theta\ge1/2$.

We have $s\ge1$. Otherwise the integer supplied by the hypothesis
would be divisible by every member of $\mathcal F$, and hence
by $Q$. Its absolute value is at most $(Q+K)/2<Q$, because
$K<M\le Q$. It must therefore be zero. This gives
$|t|\le K/2<M/2$, contrary to $t\in V$.

Fix a subset $\mathcal B\subseteq\mathcal F$ of size $s\ge1$,
and consider the frequencies at which precisely its members
have energy at least $2D\theta^{-1}\log N$.
Put $R=\lcm(\mathcal F\setminus\mathcal B)$, with the convention
that the least common multiple of the empty set is $1$.
Then $R\mid Q$. Also $R\prod_{q\in\mathcal B}q$ is divisible
by every member of $\mathcal F$ and hence by $Q$. Thus
\begin{equation}\label{eq:quotient-period}
 \frac QR\le\prod_{q\in\mathcal B}q\le N^s.
\end{equation}
For each of the frequencies under consideration, the hypothesis
supplies a multiple of $R$ within distance $K/2$.
There are $Q/R$ such multiples in a period of length $Q$.
Their neighborhoods, viewed modulo $Q$, have total length at
most $KQ/R$, even when they overlap. By
\eqref{eq:quotient-period} and $K<N$, the frequencies associated
with this choice of $\mathcal B$ therefore occupy length at
most $N^{s+1}$.

There are at most $N^s$ choices of $\mathcal B$.
Using \eqref{eq:decay-s} and summing over $s\ge1$, we obtain
\[
 \int_V|\Phi(t)|\,dt
 \le\sum_{s\ge1}N^sN^{s+1}N^{-8s}
 =\frac{N^{-5}}{1-N^{-6}}
 =O(N^{-5}).
\]
The count uses $Q/R$, rather than $Q$ itself, so it remains
useful when the period is very large.
\end{proof}

\section{Divisibility in short intervals and uniform rational representations}
\label{sec:selection}

To apply Lemma~\ref{lem:frequency-count}, we need a suitable
subset of the prescribed set of denominators. For every short interval
that contains multiples of almost all of its reciprocal sum, the subset
must provide one integer divisible by all relevant prime powers.
We obtain this property in three steps. First we estimate only the
factors that occur in the given set. We then allow a growing collection
of candidate integers and bound the reciprocal sum missed by all of
them. Finally we pass to a subset whose ratio of reciprocal sum to
prime weight increases whenever the required property fails.
The selection depends only on divisibility, not on the target $r$.
Under the additional bound on prime powers in
Proposition~\ref{prop:uniform-smooth-block}, the Fourier estimates
then give every required rational target on the same selected set.

\subsection{Rough factors and candidate multiples in short intervals}

Throughout this section, let $N$ be sufficiently large and fix a parameter $U$ in the range
\begin{equation}\label{eq:interval-scales}
 (\log N)^{1/2}\le U\le\frac{\log N}{32},
 \qquad M=Ne^{-U},
 \qquad K=Ne^{-2U}.
\end{equation}
All estimates in this section are uniform over this range of $U$. Note that $K<M$ and $K/M=e^{-U}$.

For a finite set $B\subseteq[1,N]\cap\N$, we measure the size of the set of large primes dividing its elements by the \emph{prime weight}
\[
 h(B)=\sum_{\substack{p>(\log N)^2\\p\mid n\text{ for some }n\in B}}\frac{1}{p},
\]
where each prime $p$ is counted at most once even if it divides many elements of $B$. By \eqref{eq:prime-estimates}, $0\le h(B)\le 2\log\log N$ for all sufficiently large $N$.

We omit the small primes to make the common contribution from two
distinct candidate integers small. If $x,x'$ lie in an interval
of length $K<N$, every common prime divisor divides the nonzero
integer $x-x'$. If this difference has $r$ distinct prime divisors,
then $2^r\le |x-x'|<N$, so $r\le(\log N)/\log2$.
Each prime greater than $(\log N)^2$ contributes at most
$(\log N)^{-2}$. Hence
\begin{equation}\label{eq:pair-overlap}
 \sum_{\substack{p>(\log N)^2\\p\mid x,\ p\mid x'}}\frac{1}{p}
 \le\frac{1}{(\log N)\log 2}.
\end{equation}

The weight $h(B)$ also controls $\rec(B)$. There is an absolute constant $C_0>0$ such that
\begin{equation}\label{eq:weight-mass}
 \rec(B)\le C_0\log\log N\,e^{h(B)}
\end{equation}
for every $B\subseteq[1,N]\cap\N$. Indeed, enlarging $B$ to the set of all positive integers whose prime divisors all divide some element of $B$ gives the bound
\[
 \rec(B)
 \le\prod_{\substack{p\mid n\\\text{for some }n\in B}}\left(1-\frac{1}{p}\right)^{-1}
 \le\prod_{p\le(\log N)^2}\left(1-\frac{1}{p}\right)^{-1}
    \prod_{\substack{p>(\log N)^2\\p\mid n\text{ for some }n\in B}}\left(1-\frac{1}{p}\right)^{-1}.
\]
By \eqref{eq:prime-estimates}, the first product is $\ll\log((\log N)^2)=2\log\log N$.
For the second product, $-\log(1-1/p)=1/p+O(1/p^2)$, and $\sum_p 1/p^2$ converges, so the second product is $\ll e^{h(B)}$.
This proves \eqref{eq:weight-mass}.

Bloom \cite[Lemmas~4.1--4.3 and Proposition~5.1]{Bloom} used common prime divisors to compare candidate integers.
Omitting the primes $p\le(\log N)^2$ preserves that comparison and makes the overlap in \eqref{eq:pair-overlap} tend to zero.

We next bound the sum of reciprocals of factors that occur in a specified range. An integer is called $y$-rough when every prime factor is greater than $y$.

\begin{lemma}\label{lem:rough}
Let $y\ge 2$ and let $\mathcal{T}$ be a nonempty finite set of positive integers all of whose prime factors are strictly greater than $y$.
If $d_-$ and $d_+$ denote the smallest and largest elements of $\mathcal{T}$, then
\[
 \sum_{d\in\mathcal{T}}\frac{1}{d}
 \le 1+\frac{1+\log(d_+/d_-)}{\log y}.
\]
\end{lemma}

\begin{proof}
Consider all products $ad$ with $d\in\mathcal{T}$ and $1\le a\le\lfloor y\rfloor$.
Every prime factor of $a$ is at most $y$, whereas every prime factor of $d$ exceeds $y$.
By unique prime factorization, $d$ is uniquely determined as the product of all prime powers in $ad$ with prime base greater than $y$, and $a=(ad)/d$ is then also uniquely determined.
Hence all products $ad$ are distinct positive integers in the interval $[d_-,yd_+]$, which gives
\[
 \left(\sum_{a\le y}\frac{1}{a}\right)\left(\sum_{d\in\mathcal{T}}\frac{1}{d}\right)
 \le\sum_{d_-\le m\le yd_+}\frac{1}{m}
 \le 1+\log\frac{yd_+}{d_-}
 =1+\log y+\log(d_+/d_-).
\]
Since $\sum_{a\le y}1/a\ge\int_1^{\lfloor y\rfloor+1}\frac{dt}{t}\ge\log y$, dividing both sides by $\log y$ proves the lemma.
\end{proof}

For the rest of this section, $\Omega(n)$ denotes the number
of prime factors of $n$, counted with multiplicity.
We consider sets $A\subseteq[M,N]\cap\N$ satisfying
$\Omega(n)\le4\log\log N$ for every $n\in A$.
We write $\qp(A)$ for the set of all prime powers dividing at least one element of $A$. For a prime power $q$, an integer $x$, and an interval $I$ of length $K$, we set
\begin{gather*}
 A_q=\{n\in A\mid q\mid n\},\qquad
 A(x)=\{n\in A\mid n\mid x\},\\
 A_I=\{n\in A\mid n\text{ divides some integer in }I\}.
\end{gather*}
Thus $A_q$ selects denominators divisible by $q$, $A(x)$ selects denominators dividing $x$, and $A_I$ selects denominators with at least one multiple in $I$.
Writing $(A_I)_q$ imposes both conditions.
Because every $n\in A$ satisfies $n\ge M>K$, each $n\in A$ has at most one multiple in any interval $I$ of length $K$.

Fix an absolute constant $C_1\ge40C_0e^{20}$.
We use $C_1(\log\log N)^2$ as the threshold in the deletion
procedure below.
The next lemma shows that every prime power $q$ with large normalized mass $q\rec((A_I)_q)$ divides some integer $x_q\in I$ carrying large prime weight $h(A(x_q))$, and that altogether there cannot be many distinct integers $x_q$.

\begin{lemma}\label{lem:individual}
Let $I$ be an interval of length $K$.
For every $q\in\qp(A)$ satisfying $q\rec((A_I)_q)\ge\tfrac12C_1(\log\log N)^2$, there exists an integer $x_q\in I$ such that $q\mid x_q$ and $h(A(x_q))\ge 20$.
As $q$ ranges over all such prime powers, the number of distinct integers among the $x_q$ is strictly less than $\lceil(\log\log N)/5\rceil$.
Moreover, if $w_1,\ldots,w_s$ are any distinct integers in $I$, then
\begin{equation}\label{eq:total-weight}
 \sum_{i=1}^s h(A(w_i))
 \le h(A)+\frac{\binom{s}{2}}{(\log N)\log 2}.
\end{equation}
\end{lemma}

\begin{proof}
Fix a prime power $q\in\qp(A)$ with $q\rec((A_I)_q)\ge\tfrac12C_1(\log\log N)^2$, and set $y=\exp(U/(8\log\log N))$.
For each $n\in(A_I)_q$, factor the cofactor as $n/q=dc$, where $d$ contains all prime factors greater than $y$, with their full multiplicities, and $c$ contains the remaining prime factors.
This separation of large and small prime factors follows Liu and Sawhney \cite{LiuSawhney}.
Since $\Omega(n/q)\le4\log\log N$, we have $c\le y^{4\log\log N}=e^{U/2}$, and hence
\begin{equation}\label{eq:factor-range}
 c\le e^{U/2},\qquad
 qd=\frac{n}{c}\ge Me^{-U/2}>K,\qquad
 \frac{Me^{-U/2}}{q}\le d\le\frac{N}{q},
\end{equation}
where $Me^{-U/2}>K$ follows from \eqref{eq:interval-scales}.
In particular, the largest and smallest values of $d$ that actually occur satisfy $d_+/d_-\le (N/M)e^{U/2}=e^{3U/2}$.
Applying Lemma~\ref{lem:rough} to the set of occurring values of $d$ gives
\[
 \sum_d\frac{1}{d}
 \le 1+\frac{1+3U/2}{U/(8\log\log N)}
 \le 20\log\log N
\]
for all sufficiently large $N$. The Euler product used by Liu and Sawhney \cite{LiuSawhney} over all primes in $(y,N]$ gives a bound of order
$\log N/\log y=8(\log N)(\log\log N)/U$.
Lemma~\ref{lem:rough} replaces this by $O(\log\log N)$ because it uses
$\log(d_+/d_-)\le3U/2$ rather than $\log N$.

For each value of $d$ that occurs, let $C_d$ consist of the factors $c$ paired with $d$ in this factorization.
Thus every prime factor of each $c\in C_d$ is at most $y$.
Every $n\in(A_I)_q$ corresponds to a unique pair $(d,c)$, so
\begin{equation}\label{eq:cofactor-sum}
 q\rec((A_I)_q)=\sum_d\frac{\rec(C_d)}{d}.
\end{equation}
In \eqref{eq:cofactor-sum}, the left side is at least $\tfrac12C_1(\log\log N)^2$ and $\sum_d1/d\le20\log\log N$. Averaging therefore shows that at least one occurring $d$ satisfies
\[
 \rec(C_d)\ge\frac{C_1\log\log N}{40}.
\]

Fix such a $d$.
For every $c\in C_d$, the integer $qdc$ lies in $(A_I)_q$, so it divides some integer in $I$.
Any such integer is a multiple of $qd$.
By \eqref{eq:factor-range}, the spacing $qd$ between consecutive multiples of $qd$ exceeds the length $K$ of $I$, so $I$ contains at most one multiple of $qd$.
Because $C_d$ is nonempty, $I$ contains \emph{exactly} one multiple of $qd$, which we write as $x_q$.
Then every $qdc$ ($c\in C_d$) divides $x_q$, and in particular $q\mid x_q$.

Since every prime dividing an element of $C_d$ also divides a denominator in $A(x_q)$, we have $h(C_d)\le h(A(x_q))$. Applying \eqref{eq:weight-mass} to $C_d$ gives
\[
 e^{h(A(x_q))}\ge e^{h(C_d)}
 \ge\frac{\rec(C_d)}{C_0\log\log N}
 \ge\frac{C_1}{40C_0}\ge e^{20},
\]
so $h(A(x_q))\ge 20$.

Next, let $w_1,\ldots,w_s$ be any distinct integers in $I$.
Every prime counted in any $h(A(w_i))$ is counted in $h(A)$.
If a prime $p>(\log N)^2$ appears in exactly $k$ of the sums $h(A(w_i))$, it is counted extra $k-1\le\binom{k}{2}$ times, so the extra contribution is at most the sum over all unordered pairs $\{i,j\}$ of the primes dividing both $w_i$ and $w_j$.
Applying \eqref{eq:pair-overlap} to each of the $\binom{s}{2}$ pairs proves \eqref{eq:total-weight}.

Finally, suppose there were at least $J=\lceil(\log\log N)/5\rceil$ distinct integers among the $x_q$. Applying \eqref{eq:total-weight} to $J$ of them gives
\[
 4\log\log N\le 20J\le\sum_{i=1}^J h(A(w_i))
 \le 2\log\log N+\frac{\binom{J}{2}}{(\log N)\log 2}
 =2\log\log N+o(1),
\]
a contradiction for sufficiently large $N$. Thus fewer than $J$ distinct integers occur.
\end{proof}

We next recall Croot's iterative deletion procedure \cite[Lemma~4]{CrootColour}, which we will invoke repeatedly.
Starting from any set $B\subseteq[1,N]\cap\N$, whenever there is a prime power $q\in\qp(B)$ satisfying $0<q\rec(B_q)<C_1(\log\log N)^2$, we remove all multiples of $q$ from $B$ and repeat on the remaining set.
Because each step deletes at least one integer, the process terminates at a subset $B'\subseteq B$.
Once a prime power $q$ has been removed, none of its multiples can ever reappear, and removing $B_q$ loses reciprocal sum $\rec(B_q)<C_1(\log\log N)^2/q$.
Summing over all prime powers $q\le N$ and using \eqref{eq:prime-estimates}, we see that one complete application of this procedure loses reciprocal sum at most
\begin{equation}\label{eq:cost}
 E=C_1(\log\log N)^2\sum_{q\le N}\frac{1}{q}=(C_1+o(1))(\log\log N)^3,
\end{equation}
uniformly in the starting set $B$.
The number $E$ is an upper bound for one complete application
of the deletion procedure. The set $B'$ left at the end satisfies
\begin{equation}\label{eq:class-condition}
 q\rec(B'_q)\ge C_1(\log\log N)^2\qquad(q\in\qp(B')).
\end{equation}
There are no conditions to check when $B'$ is empty.

We next show that the candidates $w_1,\ldots,w_s$ account for
almost all of $\rec(A_I)$. Different prime powers in one denominator
may divide different candidates, even when the denominator itself
divides none of them. We control these missed denominators by a
bound for the number of divisors of a product of differences.
Croot \cite[Section~6]{CrootColour} uses differences from two
candidates. Here we need to sum the divisor bound uniformly
for a number of candidates that grows with $N$.
For background on moments of the divisor function, see
\cite{Ramanujan,Wilson} and \cite[Section~18.2]{HardyWright}.
We include a direct proof of the bound needed here because $s$
is allowed to grow with $N$.

\begin{lemma}\label{lem:divisor-moments}
Let $\tau(v)$ be the number of positive divisors of $v\in\N$. For every integer $s\ge 1$ and every real number $T\ge 1$,
\begin{equation}\label{eq:divisor-moment}
 \sum_{v\le T}\tau(v)^s\le T(1+\log T)^{2^s-1}.
\end{equation}
Therefore, if $w_1,\ldots,w_s$ are distinct integers in an interval $I$ of length $K\ge 2$, then
\begin{equation}\label{eq:difference-moment}
 \sum_{\substack{x\in I\cap\Z\\x\ne w_1,\ldots,w_s}}
  \tau\!\left(\left|\prod_{i=1}^s(x-w_i)\right|\right)
 \le 2K(1+\log K)^{2^s-1}.
\end{equation}
\end{lemma}

\begin{proof}

Let $\tau_k(n)$ count the ordered tuples of $k$ positive integers
whose product is $n$. We first show that
\[
 \tau(n)^s\le\tau_{2^s}(n).
\]
Both sides are multiplicative, so it is enough to take $n=p^a$.
An ordered tuple of $s$ divisors of $p^a$ is specified by
$(b_1,\ldots,b_s)\in\{0,\ldots,a\}^s$.
For each integer $j\in\{1,\ldots,a\}$, form the subset
\[
 J_j=\{i\in\{1,\ldots,s\}\mid b_i\ge j\}.
\]
For each of the $2^s$ possible subsets $J$, let $c_J$ be the
number of indices $j$ for which $J_j=J$.
Then $\sum_Jc_J=a$, and the numbers $c_J$ recover the original
tuple because
\[
 b_i=\sum_{J\ni i}c_J.
\]
The map is therefore injective. The nonnegative integer tuples
$(c_J)$ with total $a$ are counted by $\tau_{2^s}(p^a)$,
which proves the pointwise bound.

For any positive integer $k$, count the first $k-1$ factors
before choosing the final one. This gives
\[
 \begin{aligned}
 \sum_{n\le T}\tau_k(n)
 &=\sum_{\substack{n_1\cdots n_{k-1}\le T}}
     \left\lfloor\frac{T}{n_1\cdots n_{k-1}}\right\rfloor\\
 &\le T\left(\sum_{m\le T}\frac1m\right)^{k-1}
 \le T(1+\log T)^{k-1}.
 \end{aligned}
\]
For $k=1$, this is the bound $\lfloor T\rfloor\le T$.
Taking $k=2^s$ proves \eqref{eq:divisor-moment} with constant
one for every $s\ge1$.

For positive integers $u,v$, prime factorization gives
$\tau(uv)\le\tau(u)\tau(v)$.
Apply this repeatedly to the product in
\eqref{eq:difference-moment}, and then apply H\"older's inequality
with $s$ equal exponents. We obtain
\[
 \sum_{\substack{x\in I\cap\Z\\x\ne w_1,\ldots,w_s}}
  \tau\!\left(\left|\prod_{i=1}^s(x-w_i)\right|\right)
 \le\prod_{i=1}^s\left(\sum_{\substack{x\in I\cap\Z\\x\ne w_1,\ldots,w_s}}
  \tau(|x-w_i|)^s\right)^{1/s}.
\]
For each fixed $i$, as $x$ varies over $I\cap\Z\setminus\{w_1,\ldots,w_s\}$, the distance $|x-w_i|$ is a positive integer at most $K$, and each value occurs at most twice (once to the left of $w_i$ and once to the right).
Applying \eqref{eq:divisor-moment} bounds each inner sum by $2K(1+\log K)^{2^s-1}$, proving \eqref{eq:difference-moment}.
\end{proof}

\begin{lemma}\label{lem:cover}
Suppose $A\subseteq[M,N]\cap\N$ satisfies $\Omega(n)\le4\log\log N$ for all $n\in A$ and \eqref{eq:class-condition} with $B'=A$.
For an interval $I$ of length $K$, let $w_1,\ldots,w_s$ be the distinct integers supplied by Lemma~\ref{lem:individual}.
If $s\ge 1$, then
\begin{equation}\label{eq:cover}
 \sum_{i=1}^s\rec(A(w_i))\ge\rec(A_I)-E.
\end{equation}
\end{lemma}

\begin{proof}
First discard simultaneously from $A_I$ all denominators divisible by any prime power $q$ with $q\rec((A_I)_q)<\tfrac12C_1(\log\log N)^2$.
Summing over all $q\le N$, the total reciprocal mass removed is at most $\sum_{q\le N}\frac{C_1(\log\log N)^2}{2q}=E/2$.

Now consider any surviving denominator $n\in A_I$ that divides none of $w_1,\ldots,w_s$.
By definition of $A_I$, $n$ divides some integer $x\in I\cap\Z$ (which is unique because $n\ge M>K$), and $x\notin\{w_1,\ldots,w_s\}$ because $n$ divides none of the $w_i$.
For each prime $p\mid n$, let $q$ be the exact power of $p$ dividing $n$.
Since $n$ survived the deletion, $q\rec((A_I)_q)\ge\tfrac12C_1(\log\log N)^2$, so Lemma~\ref{lem:individual} provides some $w_i$ with $q\mid w_i$.
Because $q$ divides both $x$ and $w_i$, we have $q\mid (x-w_i)$.
As these prime powers are pairwise coprime and multiply to $n$, it follows that
\begin{equation}\label{eq:product-differences}
 n\mid\prod_{i=1}^s(x-w_i),
\end{equation}
where the product is nonzero.
For each fixed $x$, \eqref{eq:product-differences} bounds the number of such denominators $n$ by $\tau(\left|\prod_{i=1}^s(x-w_i)\right|)$, and each contributes at most $1/M$ to the reciprocal sum.
By \eqref{eq:difference-moment}, the total reciprocal mass of all surviving denominators missed by $w_1,\ldots,w_s$ is at most
\[
 \frac{2K}{M}(1+\log K)^{2^s-1}.
\]
By Lemma~\ref{lem:individual}, $s<\lceil(\log\log N)/5\rceil$, so $2^s\le 2(\log N)^{(\log 2)/5}\le 2(\log N)^{1/5}$ and $\log(1+\log K)=O(\log\log N)$.
Using $K/M=e^{-U}$ and $U\ge\sqrt{\log N}$ from \eqref{eq:interval-scales}, this missed mass is at most
\[
 2\exp\!\bigl(-U+O((\log N)^{1/5}\log\log N)\bigr)=o(1).
\]
Together with the initial deletion of mass at most $E/2$, the total loss is at most $E/2+o(1)\le E$ for large $N$.
Every other element of $A_I$ belongs to at least one $A(w_i)$, so $\sum_{i=1}^s\rec(A(w_i))\ge\rec(\bigcup_{i=1}^s A(w_i))\ge\rec(A_I)-E$.
\end{proof}

\subsection{Subset selection and representing an interval of rationals}

We now select a subset for which every required interval contains
one common multiple of the relevant prime powers.
The selection follows Bloom's argument
\cite[Proposition~5.1]{Bloom}.
Here the number of candidates is allowed to grow with $N$.
The covering bound in Lemma~\ref{lem:cover} keeps the resulting
loss under control. If there are at least two candidates, we pass
to a suitable subset of the divisors of one candidate and repeat
the deletion. We choose this subset so that the ratio of reciprocal
sum to prime weight increases. At the same time, the prime weight
decreases by at least $10$, which ensures that the process stops.

\begin{proposition}\label{prop:selection}
There is an absolute constant $C_2>0$ with the following property.
Suppose $A^*\subseteq[M,N]\cap\N$ satisfies $\Omega(n)\le4\log\log N$ for every $n\in A^*$ and $\rec(A^*)\ge C_2(\log\log N)^4$.
Then $A^*$ contains a subset $A$ satisfying \eqref{eq:class-condition} and $\rec(A)\gg(\log\log N)^3$ such that, for every interval $I$ of length $K$ with
\[
 \rec(A\setminus A_I)\le\frac{\rec(A)}{\log\log N},
\]
some integer in $I$ is divisible by every $q\in\qp(A)$ satisfying $q\rec((A_I)_q)\ge\tfrac12C_1(\log\log N)^2$.
\end{proposition}

\begin{proof}
For any subset $B\subseteq A^*$, define its shifted weight
\[
 w(B)=\max\{10,h(B)-10\}.
\]
This weight is positive and nondecreasing with inclusion.
The lower bound $10$ allows division by $w(B)$ after deletions.
Subtracting $10$ gives a strict saving when we compare the sum
of several new weights with the old weight.

Apply Croot's deletion procedure preceding \eqref{eq:class-condition} to $A^*$ to obtain an initial set $A$ satisfying \eqref{eq:class-condition}, and set $d=\rec(A)/w(A)$.
Since $w(A)\le 2\log\log N$ and $E\le 2C_1(\log\log N)^3$ by \eqref{eq:cost}, choosing $C_2=16C_1$ ensures that
\[
 d\ge\frac{C_2(\log\log N)^4-E}{2\log\log N}\ge 2E
\]
for sufficiently large $N$. We will iteratively replace $A$ by smaller subsets while preserving \eqref{eq:class-condition} and $d\ge 2E$.

Suppose the current set $A$ fails the conclusion for some interval $I$ of length $K$ with $\rec(A\setminus A_I)\le\rec(A)/\log\log N$.
Let $w_1,\ldots,w_s$ be the distinct integers produced by Lemma~\ref{lem:individual}.
Then $s\ge2$.
If $s=1$, the integer $w_1$ is the required common multiple.
If $s=0$, no prime power needs to divide it, so any integer in
$I$ works. Such an integer exists because $K\ge2$.

Set $A_i=A(w_i)$ for $1\le i\le s$. Equation~\eqref{eq:cover} gives
\[
 \sum_{i=1}^s\rec(A_i)\ge\rec(A_I)-E\ge\left(1-\frac{1}{\log\log N}\right)\rec(A)-E.
\]
Apply Croot's deletion procedure separately to each $A_i$ to obtain $B_i\subseteq A_i$ satisfying \eqref{eq:class-condition}. Each deletion loses at most $E$, so
\begin{equation}\label{eq:new-mass}
 \sum_{i=1}^s\rec(B_i)\ge\left(1-\frac{1}{\log\log N}\right)\rec(A)-(s+1)E.
\end{equation}
The sets $A_i$ are pairwise disjoint. Indeed, a common member
$n$ would divide $w_i-w_j$, although
$0<|w_i-w_j|\le K<M\le n$. The subsets $B_i$ are therefore
pairwise disjoint as well.

For the weights, Lemma~\ref{lem:individual} gives $h(A_i)\ge 20$ for every $i$, so $w(B_i)\le w(A_i)=h(A_i)-10$ and $w(A)=h(A)-10$.
Since $s=O(\log\log N)$, the error in
\eqref{eq:total-weight} is less than $1$ for all sufficiently
large $N$, uniformly in $s$. Therefore
\begin{equation}\label{eq:new-weight}
 \sum_{i=1}^s w(B_i)
 \le\sum_{i=1}^s h(A_i)-10s
 \le h(A)-10s+1
 =w(A)-10(s-1)+1.
\end{equation}
Subtracting $d$ times \eqref{eq:new-weight} from \eqref{eq:new-mass} and substituting $\rec(A)=d\,w(A)$ gives
\[
 \sum_{i=1}^s\bigl(\rec(B_i)-d\,w(B_i)\bigr)
 \ge d\left(10(s-1)-\frac{w(A)}{\log\log N}-1\right)-(s+1)E.
\]
For large $N$, we have $w(A)/\log\log N\le2$. Since $s\ge 2$, the parenthesized factor is at least $10(s-1)-3\ge 7(s-1)$. Using $d\ge 2E$, the right side is at least
\[
 14(s-1)E-(s+1)E=(13s-15)E>0.
\]
Therefore, there exists an index $i$ such that
\begin{equation}\label{eq:ratio-increase}
 \frac{\rec(B_i)}{w(B_i)}>d.
\end{equation}
In particular, $B_i$ is nonempty. Replace $A$ by $B_i$. Condition~\eqref{eq:class-condition} holds by construction, and \eqref{eq:ratio-increase} preserves $d\ge2E$.

To see that this loop must terminate, pick any $j\ne i$.
Every prime counted in both $h(A_i)$ and $h(A_j)$ divides $w_i-w_j$, so by \eqref{eq:pair-overlap} their overlap is at most $1/((\log N)\log 2)$.
Since all primes in $h(A_i)$ and $h(A_j)$ belong to $h(A)$ and $h(A_j)\ge 20$, we have
\[
 h(B_i)\le h(A_i)\le h(A)-h(A_j)+\frac{1}{(\log N)\log 2}\le h(A)-10
\]
for large $N$.
Thus each replacement decreases the nonnegative quantity $h(A)$ by at least $10$.
Since initially $h(A)\le 2\log\log N$, the process terminates after finitely many steps.
At termination, no failing interval exists, and the final set satisfies $\rec(A)=d\,w(A)\ge 20E\gg(\log\log N)^3$.
\end{proof}

We now combine Proposition~\ref{prop:selection} with the Fourier inversion and minor arc count of Section~\ref{sec:fourier}.
Because the selected set $C$ is fixed before any target rational $r$ is chosen, the same set $C$ represents every integer multiple of $1/\lcm(C)$ in the stated interval.

\begin{proposition}\label{prop:uniform-smooth-block}
There is an absolute constant $C_2>0$ such that the following holds for all sufficiently large real numbers $x$. Suppose $(\log x)^{1/2}\le U\le (\log x)/32$, and let $A_0\subseteq[xe^{-U},x]\cap\N$ satisfy
\[
 \rec(A_0)\ge C_2(\log\log x)^4,
 \qquad \Omega(n)\le 4\log\log x\quad(n\in A_0).
\]
Suppose further that every prime power dividing an element of $A_0$ is at most $xe^{-8U}$. Then there exists a subset $C\subseteq A_0$ with $\rec(C)\gg(\log\log x)^3$ such that every rational number $r$ satisfying
\begin{equation}\label{eq:targets-on-interval}
 \frac{1}{3}\le r\le\frac{\rec(C)}{2},
 \qquad \lcm(C)r\in\Z
\end{equation}
is the reciprocal sum of a subset of $C$.
\end{proposition}

\begin{proof}
Set $M=xe^{-U}$ and $K=xe^{-2U}$, and apply Proposition~\ref{prop:selection} with $x$ in place of $N$.
We obtain a subset $C\subseteq A_0$ with
$\rec(C)\gg(\log\log x)^3$. Put $Q=\lcm(C)$.
The selected set satisfies
\begin{equation}\label{eq:selected-interval-properties}
 q\rec(C_q)\ge C_1(\log\log x)^2\qquad\text{for all }q\in\qp(C).
\end{equation}
Moreover, for every interval $I$ of length $K$ with $\rec(C\setminus C_I)\le\rec(C)/\log\log x$, some integer in $I$ is divisible by every $q\in\qp(C)$ satisfying $q\rec((C_I)_q)\ge\tfrac12C_1(\log\log x)^2$.

Since every prime power dividing an element of $C$ is at most $xe^{-8U}$, we have $Q\mid\mathcal{L}(xe^{-8U})$, and \eqref{eq:prime-estimates} gives
\begin{equation}\label{eq:interval-period}
 \log Q\ll xe^{-8U}.
\end{equation}
Now fix any rational $r$ satisfying \eqref{eq:targets-on-interval} and set $\theta=r/\rec(C)\in(0,1/2]$.
Applying Lemma~\ref{lem:inversion} to $C$, the variance bounds \eqref{eq:variance} give $r/(2x)\le\sigma^2\le r/M$.
Because $r\ge 1/3$, $\rec(C)\le 1+\log x$, and $U\le(\log x)/32$, we have
\begin{equation}\label{eq:interval-variance}
 M\sigma\ge\frac{x^{15/32}}{\sqrt{6}}\longrightarrow\infty,
 \qquad
 \sigma^2\le\frac{1+\log x}{2x^{31/32}}\longrightarrow 0,
\end{equation}
uniformly in $U$ and $r$. By \eqref{eq:central}, the major arc integral over $[-M/2,M/2]$ is positive and tends to $+\infty$ uniformly in $U$ and $r$.

We split the minor arcs $\mathfrak{m}=[-Q/2,Q/2]\setminus[-M/2,M/2]$ into two regions according to how much reciprocal mass of $C$ misses $I_t=[t-K/2,t+K/2]$.

First, let $V_1$ be the set of $t\in\mathfrak{m}$ for which $\rec(C\setminus C_{I_t})>\rec(C)/\log\log x$.
For every $n\in C\setminus C_{I_t}$, \eqref{eq:distance-from-multiple} gives $\dist{t/n}^2\ge K^2/(4xn)$.
Since $8\theta(1-\theta)\ge 4\theta=4r/\rec(C)$, substituting this into \eqref{eq:decay} gives
\[
 |\Phi(t)|
 \le\exp\!\left(-\frac{rK^2}{x\log\log x}\right)
 \le\exp\!\left(-\frac{K^2}{3x\log\log x}\right).
\]
Since $V_1$ has measure at most $Q$, \eqref{eq:interval-period} and $K^2/x=xe^{-4U}$ give
\begin{equation}\label{eq:first-interval-minor}
 \int_{V_1}|\Phi(t)|\,dt
 \le\exp\!\left(O(xe^{-8U})-\frac{xe^{-4U}}{3\log\log x}\right)=o(1),
\end{equation}
because $xe^{-4U}\ge x^{7/8}$ and $e^{4U}/\log\log x\to\infty$ uniformly in $U$.

On the remaining minor arc region $V_2=\mathfrak{m}\setminus V_1$, we have $\rec(C\setminus C_{I_t})\le\rec(C)/\log\log x$.
Each $n\in C$ is divisible by exactly $\Omega(n)$ prime powers.
We therefore apply Lemma~\ref{lem:frequency-count} with
$\mathcal F=\qp(C)$ and multiplicity bound $4\log\log x$.
If
\[
 E_q(t)<8\theta^{-1}(\log x)(\log\log x),
\]
then \eqref{eq:distance-from-multiple}, $q\le xe^{-8U}$,
and $\theta=r/\rec(C)\ge1/(3\rec(C))$ give
\begin{equation}\label{eq:missing-class-interval}
 \begin{split}
 q\rec\bigl(C_q\setminus(C_{I_t})_q\bigr)
 &\le\frac{4qx}{K^2}E_q(t)\\
 &\le96\rec(C)(\log x)(\log\log x)e^{-4U}
 =o(1).
 \end{split}
\end{equation}
This is uniform because $\rec(C)\le1+\log x$ and
$U\ge\sqrt{\log x}$.
Subtracting \eqref{eq:missing-class-interval} from
\eqref{eq:selected-interval-properties} shows that
\[
 q\rec((C_{I_t})_q)\ge\tfrac12C_1(\log\log x)^2.
\]
The selection property now supplies one integer in $I_t$
divisible by every prime power below the energy threshold.
Lemma~\ref{lem:frequency-count} gives
$\int_{V_2}|\Phi(t)|\,dt=O(x^{-5})$.

Combining this with \eqref{eq:first-interval-minor}, the total minor arc integral is $o(1)$, whereas the major arc integral tends to $+\infty$.
By \eqref{eq:arc-split}, $\Pr(T=r)>0$, so $r$ is the reciprocal sum of a subset of $C$.
\end{proof}

The interval of targets is needed when the original denominators
are restored. If $C$ represents $pa/Q$, then multiplying the selected
denominators by $p$ gives a representation of $a/Q$ in $pC$.
Thus $pC$ represents every integer multiple of $1/Q$ in the
corresponding scaled interval. In the application all cofactors are
smaller than $p$, so $p\nmid Q$.

\section{Recursive decomposition and proof of \texorpdfstring{Theorem~\ref{thm:one}}{Theorem 1.1}}
\label{sec:decomposition}

We now pass from the interval representation in
Proposition~\ref{prop:uniform-smooth-block} to arbitrary prescribed
denominators. The required conclusion is the partition in
Proposition~\ref{prop:ambient-decomposition}.
Every extracted set contains a representation of one and also keeps
an interval of represented values. The remaining set has a controlled
reciprocal sum.

The interval property is needed because the induction is applied
to cofactor sets. Multiplying their denominators by a large prime
preserves an interval of possible values, but may leave the entire
reciprocal sum below one. We therefore combine the returned sets
before recording them as completed parts of the partition.
The following addition rule and the fixed choice of endpoint error
allow this operation to be repeated without changing the conditions
required by the induction.

\subsection{Adding rational grids}

For any finite set $D\subseteq\N$, let
\[
 \mathcal{S}(D)=\{\rec(B)\mid B\subseteq D\}
\]
be the set of all reciprocal subsums of $D$ (including $0=\rec(\varnothing)$).
Whenever $D_1$ and $D_2$ are disjoint, taking unions of subsets gives the sumset inclusion $\mathcal{S}(D_1)+\mathcal{S}(D_2)\subseteq\mathcal{S}(D_1\cup D_2)$.
Let\(g=\gcd(q_1,q_2)\). The next lemma shows that adding intervals on the two grids costs at most \(1/g\) at each endpoint.

\begin{lemma}\label{lem:two-grids}
Let $q_1,q_2$ be positive integers, and put $g=\gcd(q_1,q_2)$ and $q=\lcm(q_1,q_2)$. If $[a_1,b_1]$ and $[a_2,b_2]$ are real intervals of length at least $1/g$, then
\begin{equation}\label{eq:grid-addition}
 (q_1^{-1}\Z\cap[a_1,b_1])+(q_2^{-1}\Z\cap[a_2,b_2])
 \supseteq q^{-1}\Z\cap[a_1+a_2+1/g,\ b_1+b_2-1/g].
\end{equation}
\end{lemma}

\begin{proof}
Take $t$ in the set on the right side of \eqref{eq:grid-addition}.
Since $q=q_1q_2/g$ and $q_1/g,q_2/g$ are coprime, B\'ezout's
identity gives integers $m,n$ with
\[
 \frac{q_2}{g}m+\frac{q_1}{g}n=qt.
\]
Thus $x=m/q_1$ satisfies $q_1x\in\Z$ and $q_2(t-x)\in\Z$.
The difference between any two such choices of $x$ belongs to
$q_1^{-1}\Z\cap q_2^{-1}\Z=g^{-1}\Z$.
To check this identity, note that $q_1z,q_2z\in\Z$ implies
$gz\in\Z$, because $g$ is an integer linear combination of
$q_1,q_2$. The converse follows from $g\mid q_1,q_2$.
Adding any integer multiple of $1/g$ to one solution gives
another. The possible first terms therefore form a translate
of $g^{-1}\Z$.

To put both terms in their required intervals, we need
\[
 x\in[a_1,b_1]\cap[t-b_2,t-a_2].
\]
This intersection has length at least $1/g$.
Indeed, each original interval has length at least $1/g$, and the bounds
on $t$ give
\[
 t-a_2-a_1\ge1/g,
 \qquad b_1-(t-b_2)\ge1/g.
\]
These four inequalities compare each upper endpoint with each
lower endpoint. Every closed interval of length at least $1/g$
meets a translate of $g^{-1}\Z$. Choose a solution there and
write $t=x+(t-x)$. This proves \eqref{eq:grid-addition}.
\end{proof}

In our recursion below, we will merge two grids only when $g=\gcd(q_1,q_2)>N^3$, ensuring that each merge loses at most $N^{-3}$ at each endpoint.

\subsection{Recursive decomposition over large primes}

 Fix a sufficiently large integer \(N\)throughout the recursion. For a positive integer $Q$, define the prime weight
\[
 h_N(Q)=\sum_{\substack{p\mid Q\\p>(\log N)^2}}\frac{1}{p}.
\]
We use the same cutoff $(\log N)^2$ at every step.
When a cofactor set is multiplied by a large prime, we keep its
associated integer $Q$, so its weight $h_N(Q)$ does not change.

For any nonempty set $D\subseteq\{1,\ldots,N\}$, define the endpoint error
\[
 \delta_N(D)=\frac{|D|-1}{N^3}.
\]
Since every element of $D$ is at most $N$, we have $\rec(D)\ge |D|/N$, and therefore
\begin{equation}\label{eq:cardinality-error}
 0\le\delta_N(D)\le\frac{\rec(D)}{N^2}.
\end{equation}
Our recursive decomposition will extract pairwise disjoint subsets $D\subseteq\{1,\ldots,N\}$, each equipped with an associated integer $Q\in\N$ satisfying
\begin{equation}\label{eq:decomposition-properties}
 \begin{gathered}
 Q\mid\lcm(D),\qquad h_N(Q)\ge 20,\\
 Q^{-1}\Z\cap\left[\frac{\rec(D)}{4}+\delta_N(D),\ \frac{\rec(D)}{2}-\delta_N(D)\right]
 \subseteq\mathcal{S}(D),\\
 1\in\mathcal{S}(D).
 \end{gathered}
\end{equation}
The three lines of \eqref{eq:decomposition-properties} have
different roles. The prime weight will ensure that the returned sets
can be put into few groups with large common divisors.
The interval in the second line provides choices of values that can
be scaled and added. The last line is used at the end, since a set
avoiding reciprocal sum one cannot contain any completed part
with that property.
We allow $Q\mid\lcm(D)$ rather than requiring equality.
When a cofactor set is multiplied by a large prime $p$, we keep
its associated $Q$. The middle interval is then preserved with
its size divided by $p$, although the representation of one may
be lost. Lemma~\ref{lem:ambient-fusion} will recover that last
property by combining disjoint returned sets.

We first adapt Proposition~\ref{prop:uniform-smooth-block} to the fixed cutoff $(\log N)^2$.

\begin{lemma}\label{lem:fixed-ambient-native}
There exist absolute constants $A_0,c_0>0$ such that the following holds for all sufficiently large $N$. Suppose
\[
 \exp\bigl((\log\log N)^{10}\bigr)\le x\le N,
 \qquad \sqrt{\log x}\le u\le\frac{\log x}{32}.
\]
Let $A_0'\subseteq[xe^{-u},x]\cap\N$ satisfy $\Omega(n)\le 4\log\log x$ for all $n\in A_0'$, and assume every prime power dividing an element of $A_0'$ is at most $xe^{-8u}$.
If $\rec(A_0')\ge A_0(\log\log N)^4$, then there exists a nonempty subset $D\subseteq A_0'$ satisfying \eqref{eq:decomposition-properties} with $Q=\lcm(D)$ and $\rec(D)\ge c_0(\log\log N)^2\log\log x$.
In fact, $D$ represents every rational $r$ with $1/3\le r\le\rec(D)/2$ and $Qr\in\Z$.
\end{lemma}

\begin{proof}
Use $M=xe^{-u}$ and $K=xe^{-2u}$.
The parameter $N$ remains fixed, so we take
\[
 E_x=C_1(\log\log N)^2\sum_{q\le x}\frac1q
       \asymp(\log\log N)^2\log\log x.
\]
We check the changes needed in Propositions~\ref{prop:selection}
and~\ref{prop:uniform-smooth-block}.
For a nonempty $B\subseteq\{1,\ldots,\lfloor x\rfloor\}$,
the Euler product argument in \eqref{eq:weight-mass} gives
\begin{equation}\label{eq:ambient-euler}
 \rec(B)\le C_0\log\log N\,
       \exp\bigl(h_N(\lcm(B))\bigr).
\end{equation}
Also $h_N(\lcm(B))\le2\log\log x$.
Two distinct integers at distance less than $x$ have common
prime weight above $(\log N)^2$ at most
\[
 \frac{\log x}{(\log N)^2\log2}
 \le\frac1{(\log x)\log2}.
\]
Thus the comparison of distinct candidates remains valid at scale $x$.

Repeat Lemma~\ref{lem:individual} using
$\Omega(n)\le4\log\log x$.
The factor estimate gives $\sum_d1/d\le20\log\log x$.
A class satisfying $q\rec((A_I)_q)\ge\tfrac12C_1(\log\log N)^2$ therefore gives
a cofactor set $C_d$ with
\[
 \rec(C_d)\ge\frac{C_1(\log\log N)^2}{40\log\log x}
 \ge\frac{C_1\log\log N}{40}.
\]
Equation~\eqref{eq:ambient-euler} and $C_1\ge40C_0e^{20}$
then give a candidate $x_q\in I$ with
$h_N(\lcm(A(x_q)))\ge20$.
The comparison of prime weights gives fewer than
$\lceil(\log\log x)/5\rceil$ distinct candidates.

Let $w_1,\ldots,w_s$ be the distinct candidates. We bound the covering loss in two steps.
In $A_I$, first delete all denominators belonging to a class with
$q\rec((A_I)_q)<\tfrac12C_1(\log\log N)^2$. This costs at most $E_x/2$.
If $s=0$, no prime power class meets the threshold. Every $n\in A_I$
exceeds $1$ and hence belongs to a class removed in this step, so
$\rec(A_I)\le E_x/2$. Suppose now that $s\ge1$.
For the denominators that remain and divide none of the candidates,
Lemma~\ref{lem:divisor-moments} gives the bound
\[
 2\exp\!\bigl(-u+O((\log x)^{1/5}\log\log x)\bigr)=o(1).
\]
The last estimate is uniform because $u\ge\sqrt{\log x}$ and
$\log x\ge(\log\log N)^{10}\to\infty$.
In either case the complete covering loss is at most $E_x/2+o(1)\le E_x$,
and the candidates satisfy
\[
 \sum_{i=1}^s\rec(A(w_i))\ge\rec(A_I)-E_x.
\]

Use the weight
\[
 w(B)=\max\{10,h_N(\lcm(B))-10\},
\]
with $w(\varnothing)=10$.
It is at most $2\log\log x$ for large $N$.
Choosing $A_0$ large enough gives
\[
 \frac{\rec(A_0')-E_x}{2\log\log x}\ge2E_x,
\]
because
$E_x\log\log x\ll(\log\log N)^2(\log\log x)^2
\le(\log\log N)^4$.
The selection proof in Proposition~\ref{prop:selection} now applies
with this covering loss and this weight.
It gives a subset $D$ with
\[
 \rec(D)\ge20E_x,
 \qquad q\rec(D_q)\ge C_1(\log\log N)^2\quad(q\in\qp(D)).
\]
It also gives the following property. If an interval $I$ of length
$K$ satisfies
\[
 \rec(D\setminus D_I)\le\frac{\rec(D)}{\log\log x},
\]
then $I$ contains an integer divisible by every $q\in\qp(D)$
for which $q\rec((D_I)_q)\ge\tfrac12C_1(\log\log N)^2$.
The denominator in this condition is $\log\log x$, since the
upper bound for the total weight is measured at scale $x$.

Put $Q=\lcm(D)$ and fix a target $r\in[1/3,\rec(D)/2]$ with
$Qr\in\Z$. Apply Lemma~\ref{lem:inversion} with $\theta=r/\rec(D)$.
As in \eqref{eq:interval-variance},
\[
 M\sigma\ge\frac{x^{15/32}}{\sqrt6}\longrightarrow\infty,
 \qquad
 \sigma^2\le\frac{1+\log x}{2x^{31/32}}\longrightarrow0.
\]
These limits are uniform for the permitted $x,u,r$.
Also $Q\mid\mathcal L(xe^{-8u})$, so $\log Q\ll xe^{-8u}$.
Split the minor arcs $\mathfrak m=[-Q/2,Q/2]\setminus[-M/2,M/2]$
according to the mass missed by $I_t$. Let $V_1$ consist of the
$t\in\mathfrak m$ for which
$\rec(D\setminus D_{I_t})>\rec(D)/\log\log x$.
The integral of $|\Phi(t)|$ over $V_1$ is at most
\[
 \exp\!\left(O(xe^{-8u})-
                 \frac{xe^{-4u}}{3\log\log x}\right)=o(1),
\]
by the calculation in \eqref{eq:first-interval-minor}.

On $V_2=\mathfrak m\setminus V_1$, apply Lemma~\ref{lem:frequency-count}
with $\mathcal F=\qp(D)$ and multiplicity bound $4\log\log x$.
If $E_q(t)<8\theta^{-1}(\log x)(\log\log x)$, then
\eqref{eq:distance-from-multiple} and $r\ge1/3$ give
\[
 \begin{aligned}
 q\rec\bigl(D_q\setminus(D_{I_t})_q\bigr)
 &\le\frac{4qx}{K^2}E_q(t)\\
 &\le96\rec(D)(\log x)(\log\log x)e^{-4u}=o(1).
 \end{aligned}
\]
The class lower bound then gives
$q\rec((D_{I_t})_q)\ge\tfrac12C_1(\log\log N)^2$ for all sufficiently large $N$.
The selected set therefore supplies the common multiple required
by Lemma~\ref{lem:frequency-count}.
It follows that $\int_{V_2}|\Phi(t)|\,dt=O(x^{-5})$.
The full minor arc contribution is $o(1)$, while the major arc
contribution is positive and tends to infinity.
Thus $r\in\mathcal S(D)$ by \eqref{eq:arc-split}.

Finally, \eqref{eq:ambient-euler} gives
\[
 h_N(Q)\ge\log\!\left(\frac{\rec(D)}{C_0\log\log N}\right)
 \ge\log\bigl(c\log\log N\,\log\log x\bigr)\ge20
\]
for large $N$. The last step is uniform because
$\log\log x\ge10\log_3N$.
Since $\rec(D)\ge20E_x\to\infty$, the target $1$ and the interval
in \eqref{eq:decomposition-properties} lie in $[1/3,\rec(D)/2]$.
All the required properties follow.
\end{proof}

In the application below, restoring the original denominators changes
a cofactor set $C_0$ into $pC_0$. Equation~\eqref{eq:small-scaled-sums}
will show that its reciprocal sum is less than $1/10$.
Such a set cannot represent one by itself, although it still
represents its stated interval on the associated grid.
The next lemma combines these sets. It restores the representation
of one and leaves a remainder of reciprocal sum $O(\log\log N)$.

\begin{lemma}\label{lem:ambient-fusion}
Let $N$ be sufficiently large, and let
$D_1,\ldots,D_m\subseteq\{1,\ldots,N\}$ be nonempty pairwise
disjoint sets with $\rec(D_i)\le1/10$.
Suppose that each $D_i$ has an associated positive integer $Q_i$
satisfying the first two lines of
\eqref{eq:decomposition-properties}.
Then there is a disjoint partition
\[
 \bigcup_{i=1}^mD_i=E\sqcup B_1\sqcup\cdots\sqcup B_r
\]
such that $\rec(E)\ll\log\log N$.
Each $B_j$ is a union of some of the $D_i$ and has an associated
integer satisfying all of \eqref{eq:decomposition-properties}.
The case $r=0$ is allowed.
\end{lemma}

\begin{proof}
Form a graph with vertex set $\{1,\ldots,m\}$.
Join distinct vertices $i,j$ when $\gcd(Q_i,Q_j)>N^3$.
We first bound its number of connected components.
Choose one representative from each component.
For any two representatives, their associated integers have
greatest common divisor at most $N^3$.
This common divisor has at most $3\log N/\log2$ distinct prime
factors. Their common weight above $(\log N)^2$ is therefore
at most $3/((\log N)\log2)$.

Every representative has weight at least $20$, whereas the
weight of all available primes is at most $2\log\log N$.
If there were at least $J=\lceil(\log\log N)/5\rceil$ components,
choose one representative from each of $J$ of them.
The same comparison as in \eqref{eq:total-weight} would give
\[
 4\log\log N\le20J
 \le2\log\log N+\binom J2\frac3{(\log N)\log2}
 =2\log\log N+o(1),
\]
a contradiction. Thus there are $O(\log\log N)$ components.

Fix a component with vertex set $J$.
Order its vertices $v_1,\ldots,v_k$ so that each vertex after
the first is adjacent to an earlier one. Such an order is obtained
by starting at one vertex and repeatedly adding a neighboring
vertex in the component.
For each $2\le j\le k$,
\[
 \gcd\bigl(Q_{v_j},\lcm(Q_{v_1},\ldots,Q_{v_{j-1}})\bigr)>N^3.
\]
Apply Lemma~\ref{lem:two-grids} in this order.
Each addition costs less than $N^{-3}$ at either endpoint.
For any first $v$ sets in the order, with union $D$, disjointness
gives
\begin{equation}\label{eq:error-addition}
 \sum_{j=1}^v\delta_N(D_{v_j})+(v-1)N^{-3}
 =\frac{\sum_{j=1}^v|D_{v_j}|-1}{N^3}
 =\delta_N(D).
\end{equation}
Thus \eqref{eq:error-addition} keeps the accumulated loss in the
required form.
By \eqref{eq:cardinality-error}, each interval used along the way
has length at least
\[
 \frac{\rec(D)}4-2\delta_N(D)
 \ge\frac{\rec(D)}8
 \ge\frac1{8N}>N^{-3}.
\]
The length assumption of Lemma~\ref{lem:two-grids} therefore
holds at every step.
It follows that the union $D_J=\bigcup_{i\in J}D_i$ satisfies
the first two lines of \eqref{eq:decomposition-properties}
with $Q_J=\lcm_{i\in J}Q_i$.

Suppose now that $\rec(D_J)\ge4$.
Take the first part of the same ordering whose union $D'$ has
reciprocal sum at least $3$.
Since every $\rec(D_i)\le1/10$, we have
$3\le\rec(D')\le3.1$.
For the integer $Q'$ associated with this partial union, all
points of
\[
 (Q')^{-1}\Z\cap
 \left[\frac{\rec(D')}4+\delta_N(D'),\
       \frac{\rec(D')}2-\delta_N(D')\right]
\]
are represented.
The bound $\delta_N(D')\le\rec(D')/N^2$ shows that this interval
contains $1$ for large $N$. Since $Q'\cdot1$ is an integer,
we have $1\in\mathcal S(D')\subseteq\mathcal S(D_J)$.
Thus $D_J$ satisfies all three lines of
\eqref{eq:decomposition-properties}.

Let $B_1,\ldots,B_r$ be the unions belonging to the components
of reciprocal sum at least $4$.
Put all other components in $E$.
There are $O(\log\log N)$ such components, each of reciprocal
sum less than $4$, so $\rec(E)\ll\log\log N$.
The component unions are disjoint, which gives the stated partition.
\end{proof}

The recursion below leaves three contributions to the remainder.
The smaller denominators cost at most $F_N(t-u)$, the omissions
in the current interval cost $O((\log\log N)^4)$, and the
cofactor remainders cost $O((u/t)F_N(8u))$, where $t=\log x$.
To see the scale of the bound, write $s=\log t$ and seek $F_N(t)$
proportional to $\exp(g(s))$. With $u=t\exp(-g(s))$, we have
$\log(8u)=s-g(s)+\log 8$. After division by $(u/t)F_N(t)$,
the increment $F_N(t)-F_N(t-u)$ has size $g'(s)$, while the
cofactor term has size $\exp(g(s-g(s)+\log 8)-g(s))$.
For increasing concave $g$, the latter is bounded above by
$\exp(-(g(s)-\log 8)g'(s))$. Balancing this upper bound with
$g'(s)$ suggests $g(s)g'(s)=\log(1/g'(s))+O(1)$.
At the scale $g'(s)\asymp\sqrt{\log s/s}$, the right-hand side is
$\tfrac12(\log s-\log\log s)+O(1)$. This accounts for the
$-\log_4 N$ term at $t=\log N$. The next lemma makes this choice
quantitative.

\begin{lemma}\label{lem:potential}
Let $C_3,C_4>0$ be fixed. There exists a constant $c>0$ depending
only on $C_3,C_4$ such that, for every sufficiently large $N$, there
is a nondecreasing function $F_N$ on $[0,\infty)$ with the following
properties.
\begin{enumerate}
 \item For every $t\in[(\log\log N)^{10},\log N]$, there exists $u$ satisfying $\sqrt{t}\le u\le t/32$ and $8u<t/2$ such that
 \begin{equation}\label{eq:potential-inequality}
  F_N(t)-F_N(t-u)\ge C_3(\log\log N)^4+C_4\frac{u}{t}F_N(8u).
 \end{equation}
 \item $F_N(t)\ge 1+t$ for all $0\le t\le(\log\log N)^{10}$, and
 \begin{equation}\label{eq:potential-endpoint}
  F_N(\log N)=2(\log\log N)^{10}
  \exp\!\sqrt{\log\log N\bigl(\log_3 N-\log_4 N+c\bigr)}.
 \end{equation}
\end{enumerate}
\end{lemma}

\begin{proof}
Choose $c\ge 4$ to be fixed sufficiently large in terms of $C_4$ below. For $s\ge e^2$, define $g(s)=\sqrt{s(\log s-\log\log s+c)}$, and set
\[
 F_N(t)=
 \begin{cases}
  2(\log\log N)^{10}\exp(g(e^2)), & 0\le t\le\exp(e^2),\\
  2(\log\log N)^{10}\exp(g(\log t)), & t>\exp(e^2).
 \end{cases}
\]
For $t\in[(\log\log N)^{10},\log N]$, write $s=\log t\ge 10\log_3 N$ and choose
\begin{equation}\label{eq:potential-u}
 u=t\exp(-g(s)).
\end{equation}
Since $g(s)\to\infty$ and $g(s)/s\to 0$ uniformly as $s\to\infty$, the conditions $\sqrt{t}\le u\le t/32$ and $8u<t/2$ hold for all sufficiently large $N$.

Direct differentiation gives
\begin{equation}\label{eq:potential-derivative}
 g'(s)
 =\frac{\log s-\log\log s+c+1-1/\log s}{2\sqrt{s(\log s-\log\log s+c)}}
 \sim\frac{1}{2}\sqrt{\frac{\log s}{s}}.
\end{equation}
A second differentiation gives
\[
 \begin{aligned}
 4g(s)^3g''(s)
 ={}&-(\log s-\log\log s+c)^2\\
    &+\frac{2(\log s-\log\log s+c)}{(\log s)^2}
      -\left(1-\frac1{\log s}\right)^2<0.
 \end{aligned}
\]
The inequality follows from $\log s\ge2$ and $c\ge4$.
Hence $g$ is strictly increasing and concave on $[e^2,\infty)$, and $F_N$ is nondecreasing.

By \eqref{eq:potential-u},
$\log(8u)=s-g(s)+\log8$.
For large $N$, this lies between $s/2$ and $s$, and hence
exceeds $e^2$. By concavity of $g$ and \eqref{eq:potential-derivative},
\[
 g(s)-g(\log(8u))\ge (g(s)-\log 8)g'(s)=\frac{\log s-\log\log s+c+1}{2}-o(1),
\]
which implies
\begin{equation}\label{eq:potential-ratio}
 \frac{F_N(8u)}{F_N(t)}
 =\exp\bigl(g(\log(8u))-g(s)\bigr)
 \le\bigl(e^{-(c+1)/2}+o(1)\bigr)\sqrt{\frac{\log s}{s}},
\end{equation}
uniformly for $s\ge 10\log_3 N$.

On the interval $v\in[t-u,t]$, we have $\log v=s+O(u/t)$, so $F_N(v)\ge F_N(t)/2$ for large $N$, while concavity gives $g'(\log v)\ge g'(s)$. Integrating $F_N'(v)=F_N(v)g'(\log v)/v$ over $[t-u,t]$ gives
\begin{equation}\label{eq:potential-increment}
 F_N(t)-F_N(t-u)\ge\frac{u}{2t}g'(s)F_N(t).
\end{equation}
Comparing \eqref{eq:potential-increment} with $(u/t)F_N(8u)$ via \eqref{eq:potential-derivative} and \eqref{eq:potential-ratio}, we see that their ratio is at least $(\frac{1}{4}+o(1))e^{(c+1)/2}$.
Fix $c$ large enough (depending only on $C_4$) that this ratio exceeds $2C_4$ for all sufficiently large $N$.
Half of the increment then bounds $C_4(u/t)F_N(8u)$.

For the other half, \eqref{eq:potential-u} gives $(u/t)F_N(t)=2(\log\log N)^{10}$, and since $s\le\log\log N$,
\[
 \frac{u}{2t}g'(s)F_N(t)
 =(\log\log N)^{10}g'(s)
 \gg(\log\log N)^{19/2}\sqrt{\log_3 N}
 \ge 2C_3(\log\log N)^4
\]
for large $N$. Adding the two halves proves \eqref{eq:potential-inequality}. Finally, $F_N(t)\ge 2(\log\log N)^{10}\ge 1+t$ on $[0,(\log\log N)^{10}]$, and evaluating at $t=\log N$ gives \eqref{eq:potential-endpoint}.
\end{proof}

We now assemble the recursive decomposition.
The inductive conclusion includes the whole interval in
\eqref{eq:decomposition-properties}, not just the representation
of one. This is what permits the same statement to be applied
to a cofactor set and then used again after its original
denominators are restored.

\begin{proposition}\label{prop:ambient-decomposition}
For all sufficiently large $N$, every integer $1\le x\le N$, and every set $A\subseteq\{1,\ldots,x\}$, there is a disjoint partition
\[
 A=D_1\sqcup\cdots\sqcup D_m\sqcup A_{\mathrm{C}},
\]
where $A_{\mathrm{C}}$ denotes the remainder. Each $D_i$ has an associated integer satisfying \eqref{eq:decomposition-properties}, and the remainder satisfies
\[
 \rec(A_{\mathrm{C}})\le F_N(\log x),
\]
where $F_N$ is the function from Lemma~\ref{lem:potential} for suitable absolute constants $C_3,C_4$.
\end{proposition}

\begin{proof}
Fix $C_3,C_4$ in Lemma~\ref{lem:potential} sufficiently large to dominate the absolute constants arising in the bounds for the remaining reciprocal sum below, and proceed by strong induction on the integer $x\in[1,N]$.

If $\log x\le(\log\log N)^{10}$, set $A_{\mathrm{C}}=A$ (with $m=0$). By the harmonic sum bound and Lemma~\ref{lem:potential}, $\rec(A)\le 1+\log x\le F_N(\log x)$.

Now suppose $t=\log x>(\log\log N)^{10}$. Choose $u$ as in Lemma~\ref{lem:potential} and set
\[
 x_-=\lfloor e^{t-u}\rfloor,\qquad Z=xe^{-8u},\qquad Y=\lfloor e^{8u}\rfloor.
\]
Both $x_-$ and $Y$ are positive integers strictly smaller than $x$.
Applying the induction hypothesis at $x_-$ partitions $A\cap\{1,\ldots,x_-\}$ with remaining reciprocal sum at most $F_N(t-u)$.
It remains to partition the top interval $A_{\mathrm{top}}=A\cap(x_-,x]\subseteq[xe^{-u},x]$.

First, move into $A_{\mathrm{C}}$ every $n\in A_{\mathrm{top}}$ divisible by a prime power $q>Z$ of exponent at least $2$.
For each such $q$, the multiples of $q$ up to $x$ have reciprocal sum at most $(1+\log(x/q))/q\le (1+8u)/q$.
By \eqref{eq:higher-power-tail}, the total reciprocal sum discarded here is
\begin{equation}\label{eq:induction-high-powers}
 O\bigl((1+8u)Z^{-1/2}\bigr)=o(1),
\end{equation}
uniformly since $Z\ge x^{3/4}$ and $u\le(\log x)/32$.
Let $A'$ be the remaining subset of $A_{\mathrm{top}}$.
Since $Z>\sqrt{x}$, every $n\in A'$ either has all its prime powers at most $Z$ (the \emph{smooth part}), or has a unique prime factor $p>Z$, which divides $n$ to the first power (the part with a large prime factor).

\smallskip
\noindent\emph{Smooth part.}
Among the elements of $A'$ with all prime powers at most $Z$, move into $A_{\mathrm{C}}$ those with $\Omega(n)>4\log\log x$. Using the Euler product
\[
 \sum_{n\le x}\frac{(3/2)^{\Omega(n)}}{n}
 \le\prod_{p\le x}\left(1-\frac{3}{2p}\right)^{-1}
 \ll(\log x)^{3/2},
\]
Markov's inequality bounds the discarded reciprocal sum by
\begin{equation}\label{eq:induction-omega}
 O\bigl((\log x)^{3/2-4\log(3/2)}\bigr)=o(1),
\end{equation}
since $3/2-4\log(3/2)<0$.
From the remaining smooth set, as long as its reciprocal sum is at least $A_0(\log\log N)^4$, apply Lemma~\ref{lem:fixed-ambient-native} to extract a nonempty subset $D$ satisfying \eqref{eq:decomposition-properties}, remove $D$, and repeat.
Only this selected set is removed at
each application. Any denominators omitted while finding $D$
remain available for later applications. When the process ends, the leftover smooth elements have reciprocal mass less than $A_0(\log\log N)^4$ and are placed into $A_{\mathrm{C}}$.

\smallskip
\noindent\emph{Denominators with a large prime factor.}
For each prime $p\in(Z,x]$, define the cofactor set $C_p=\{m\in\N\mid pm\in A'\}\subseteq\{1,\ldots,Y\}$.
The sets $pC_p$ are pairwise disjoint because no integer up to $x$ has two prime divisors exceeding $Z>\sqrt{x}$.
Applying the induction hypothesis at $Y$ to each $C_p$ partitions $C_p$ into extracted sets and a remaining set $C_{p,\mathrm{C}}$ of mass at most $F_N(\log Y)\le F_N(8u)$.
Scaling $C_{p,\mathrm{C}}$ back by $p$ contributes total remaining reciprocal sum at most
\begin{equation}\label{eq:cofactor-residual}
 F_N(8u)\sum_{Z<p\le x}\frac{1}{p}
 \ll\frac{u}{t}F_N(8u).
\end{equation}
Indeed, the prime version of \eqref{eq:tail-powers} gives
\[
 \sum_{Z<p\le x}\frac1p
 =\log\frac{t}{t-8u}+O\!\left(\frac1{t-8u}\right)
 \ll\frac ut.
\]
The estimate is uniform because $t-8u\ge3t/4$ and $u\ge\sqrt t$.

Now take any extracted cofactor set $C_0\subseteq C_p$ with associated integer $Q_0$, and set $D=pC_0$. For any integer $a$ satisfying
\[
 \frac{\rec(D)}{4}+\frac{\delta_N(C_0)}{p}
 \le\frac{a}{Q_0}
 \le\frac{\rec(D)}{2}-\frac{\delta_N(C_0)}{p},
\]
multiplying by $p$ places $pa/Q_0$ inside the represented interval of $C_0$ on the grid $Q_0^{-1}\Z$.
Hence some subset of $C_0$ has reciprocal sum $pa/Q_0$, and multiplying its denominators by $p$ gives a subset of $D$ with reciprocal sum $a/Q_0$.
Since $|D|=|C_0|$, we have $\delta_N(C_0)/p\le\delta_N(D)$, while $Q_0\mid\lcm(C_0)\mid\lcm(D)$ and $h_N(Q_0)\ge 20$ remain unchanged.
Thus $(D,Q_0)$ satisfies the first two lines of \eqref{eq:decomposition-properties}.

Moreover, all sets $D=pC_0$ arising across all primes $p>Z$ are pairwise disjoint and satisfy
\begin{equation}\label{eq:small-scaled-sums}
 \rec(D)\le\frac{1+\log Y}{Z}\le\left(1+\frac{t}{4}\right)e^{-3t/4}=o(1)<\frac{1}{10}.
\end{equation}
Equation~\eqref{eq:small-scaled-sums} allows us to apply
Lemma~\ref{lem:ambient-fusion} to all the sets $pC_0$ together.
It partitions their union into sets satisfying all of
\eqref{eq:decomposition-properties} and a remaining set of
reciprocal sum $O(\log\log N)$.
We place this remaining set in $A_{\mathrm{C}}$.

Collecting the bounds for the remaining reciprocal sum from $x_-$, \eqref{eq:induction-high-powers}, \eqref{eq:induction-omega}, the leftover smooth part, \eqref{eq:cofactor-residual}, and the remainder from Lemma~\ref{lem:ambient-fusion} gives
\[
 \rec(A_{\mathrm{C}})
 \le F_N(t-u)+C_3(\log\log N)^4+C_4\frac{u}{t}F_N(8u)
 \le F_N(t)
\]
by \eqref{eq:potential-inequality}. All pieces use disjoint subsets of $A$, completing the induction.
\end{proof}

\subsection{Proof of \texorpdfstring{Theorem~\ref{thm:one}}{Theorem 1.1}}

\begin{proof}[Proof of Theorem~\ref{thm:one}]
Let $A\subseteq\{1,\ldots,N\}$ have no subset with reciprocal sum $1$, and apply Proposition~\ref{prop:ambient-decomposition} with $x=N$.
Every extracted set $D_i$ would satisfy $1\in\mathcal{S}(D_i)$, which is impossible.
Hence $m=0$ and $A=A_{\mathrm{C}}$.
By \eqref{eq:potential-endpoint},
\begin{equation}\label{eq:precise-final-lambda}
 \rec(A)\le 2(\log\log N)^{10}
 \exp\!\sqrt{\log\log N\bigl(\log_3 N-\log_4 N+c\bigr)}.
\end{equation}
To absorb the factor $2(\log\log N)^{10}$ in \eqref{eq:precise-final-lambda}, replace $c$ by $C=c+1$. The exponent increases by
\[
 \frac{\log\log N}{\sqrt{\log\log N(\log_3 N-\log_4 N+c+1)}+\sqrt{\log\log N(\log_3 N-\log_4 N+c)}}
 \sim\frac{1}{2}\sqrt{\frac{\log\log N}{\log_3 N}},
\]
which exceeds $\log 2+10\log_3 N$ for all sufficiently large $N$.
This gives \eqref{eq:quantitative-bound-intro}.
Finally, since $\sqrt{\log\log N(\log_3 N-\log_4 N+C)}=(1+o(1))\sqrt{\log\log N\,\log_3 N}$, the second statement of Theorem~\ref{thm:one} follows immediately.
\end{proof}

\section*{AI use disclosure}
The authors studied and developed the methods of Bloom \cite{Bloom} and Liu and Sawhney \cite{LiuSawhney}. ChatGPT 6.2 was used interactively in the subsequent mathematical exploration, including
the development, testing, and refinement of parts of the construction and proof. 
The authors
independently verified the final arguments and take full responsibility for the paper. 

\section*{Acknowledgments}
Huixi Li is supported by the National Natural Science Foundation of China (Grant No. 12561001).

\end{document}